\documentclass[12pt, reqno, a4paper]{amsart}
\usepackage[utf8]{inputenc}
\usepackage{helvet}
\usepackage[foot]{amsaddr}
\usepackage{amsmath,amsfonts,amsthm,amssymb, verbatim,etoolbox}
\usepackage{enumitem} 
\usepackage{epigraph}
\usepackage{appendix}
\usepackage{xfrac}
\usepackage{mathtools}
\usepackage{flexisym}
\usepackage{fancyhdr}
\usepackage{bbm}
\usepackage{float}
\usepackage{graphicx}
\usepackage{xcolor}
\usepackage{hyperref}

\usepackage[margin=1in]{geometry}
\hypersetup{colorlinks=true,allcolors=red}

\numberwithin{equation}{section}
\usepackage{theoremref}

\newtheorem{theorem}{Theorem}
\newtheorem{lemma}[theorem]{Lemma}

\theoremstyle{definition}

\newtheorem{question}[theorem]{Question}
\numberwithin{theorem}{section}

\def\bpm{\begin{pmatrix}}
	\def\epm{\end{pmatrix}}

\begin{document}
	
	
	\title{Stability theorems for subsequence sum sets}%
	\author{Jagannath Bhanja}%
	\address{Department of Sciences and Humanities, Indian Institute of Information Technology, Design and Manufacturing, Kancheepuram, Chennai, India}
	\curraddr{}
	\email{jagannath@iiitdm.ac.in; jbhanja90@gmail.com}
	\thanks{}
	
	
	
	\begin{abstract}
		It is well known in additive combinatorics that the subsequence sum set of a sequence of natural numbers is minimized if and only if the sequence is an arithmetic progression with the common difference and the initial term being the same. In this paper, we prove that if the subsequence sum set contains a few more terms than the lower bound, then the sequence must be contained in such an arithmetic progression whose length is not large. We also prove similar results for a variant of the subset and subsequence sum sets. 
	\end{abstract}
	
	\maketitle
	
	
	\section{Introduction}\label{sec:introduction}
	
	\subsection{A question of Nathanson}
	
	Let $\mathbb{A} = \{(a_1, r_1), (a_2, r_2), \ldots, (a_m, r_m)\}$ be a nonempty sequence that consist of $m$ distinct integers $a_{1}, a_{2},\ldots,a_{m}$ with respective multiplicities $r_1, r_2, \ldots, r_m$, where $r_i \ge 1$ for each $i=1,2,\dots,m$. The subsequence sum set of $\mathbb{A}$ is defined as 
	\[ \Sigma(\mathbb{A}) = \left\{ \sum_{b \in \mathbb{B}} b: \mathbb{B} \subset \mathbb{A} \right\}, \]
	where it is assumed that $\sum_{b \in \mathbb{B}} b = 0$ if $B$ is an empty set. 
	
	When the repetitions $r_i$ is one for all $i$, we use the notation $A$ for $\mathbb{A}$ and $\Sigma(A)$ for $\Sigma(\mathbb{A})$, and call the set $\Sigma(A)$ the subset sum set of $A$. 
	
	The following result by Nathanson \cite{Nathanson1995} is well known in additive combinatorics.
	\begin{theorem}\cite{Nathanson1995}\label{thm:nathanson}
		Let $A$ be a set of $m$ natural numbers. Then
		\begin{equation*}
			\left|\Sigma(A)\right| \geq \frac{m(m+1)}{2}+1.
		\end{equation*}
		Moreover, if $m \geq 4$ and $\left|\Sigma(A)\right| = \frac{m(m+1)}{2}+1$, then $A = \{a, 2a, \ldots, ma\}$ for some natural number $a$. 
	\end{theorem}	
	
	We call an arithmetic progression of the form $\{a, 2a, \ldots, ma \}$ a homogeneous arithmetic progression. 
	
	In 2015, Mistri et al. \cite{Mistri2015} proved a similar result for the subsequence sum set $\Sigma(\mathbb{A})$, extending Nathanson's theorem. 
	\begin{theorem}\cite{Mistri2015}\label{thm:mistri-pandey-prakash}
		Let $m\geq 1$. Let $\mathbb{A} = \{(a_1, r_1), (a_2, r_2), \ldots, (a_m, r_m)\}$ be a finite sequence of natural numbers with $a_{1}<a_{2}<\cdots<a_{m}$. Then
		\begin{equation*}
			\left|\Sigma(\mathbb{A})\right| 
			\ge \sum_{i=1}^{m} ir_{i} + 1.
		\end{equation*}
		Furthermore, if $m \ge 4$ and $\left|\Sigma(\mathbb{A})\right|=
		\sum_{i=1}^{m} ir_{i} + 1$, then \[ \mathbb{A} = \{(a_1, r_1), (2a_1, r_2), \ldots, (ma_1, r_m)\}. \]
		That is, $\mathbb{A}$ is a homogeneous arithmetic progression. 
	\end{theorem} 
	
	We note that the lower bound $\left|\Sigma(\mathbb{A})\right| 
	\ge \sum_{i=1}^{m} ir_{i} + 1$ in the previous theorem was already established by Lev \cite{Lev1999} in 1999. For more recent results in this direction, one can see the papers \cite{BhanjaPandey2022, Bhanja2026, Dwivedi2022, JiangLi2018, JiangLi2024}. 
	
	Inspired by the infamous Freiman's $3k-4$ theorem (see \cite{Freiman1959, Freiman1973}) for the $2$-fold sumset $2A = \{a+b: a, b \in A\}$, Nathanson \cite{Nathanson1995} asked the following question for the subset sum set $\Sigma^h(A)$ of all subset sums of size $h$.  
	
	\begin{question}\cite{Nathanson1995}\label{question-restricted-sumset}
		Find all sets $A$ of natural numbers such that \[ |\Sigma^h(A)| = h|A|-h^2+1+k, \] where $k$ is a small natural number.
	\end{question} 
	The following question is the $\Sigma(A)$ version of Question \ref{question-restricted-sumset}. 
	\begin{question}\label{question}
		Find all sets $A$ of natural numbers such that \[ |\Sigma(A)| = \frac{|A|(|A|+1)}{2}+1+k, \] where $k$ is a small natural number.
	\end{question}
	
	\subsection{Answer to Nathanson's question}
	
	In 2024, Mohan et al. \cite{Mohan2024} provided a partial answer to Question \ref{question}. Their proof relied on the following theorem of Lev \cite{Lev1999}. 
	\begin{theorem}\cite{Lev1999}\label{Lev-restricted-thm}
		Let  $A=\lbrace a_{0}, a_{1}, \ldots, a_{m-1}\rbrace$ be a set of $m \geq 3$ integers such that
		$0=a_{0}<a_{1}< \cdots < a_{m-1}$ with $d(A)=1$.  Then
		\[
		\left|2^{\wedge}A\right| \geq  
		\begin{cases}
			a_{m-1}+m-2 & \text{ if } a_{k-1} \leq 2m-5 \\
			(\theta+1)m-6 & \text{ if }  a_{m-1} \geq 2m-4,
		\end{cases}
		\]
		where $2^{\wedge}A = \{a+b: a, b \in A, a \ne b\}$ is the 2-fold restricted sumset of $A$ and $\theta = \dfrac{(1+\sqrt{5})}{2} \simeq 1.618$ is the `golden ratio'.
	\end{theorem}
	
	They also extended their result to the set of subsequence sums $\Sigma(\mathbb{A})$ and to certain variations of subset and subsequence sums (which will be introduced in Section \ref{sec:s-subsequecesum}). 
	
	Recently, Carpenter et al. \cite{Carpenter2026} completely answered Question \ref{question} and proved the following theorem. 
	\begin{theorem}\cite{Carpenter2026}\label{Carpenter-theorem}
		Let $m \ge 4$ and $0 \le k \le m-4$ be integers. Let $A$ be a set of $m$ natural numbers. Then 
		\[ |\Sigma(A)| \le \frac{m(m+1)}{2}+k+1 \] 
		if and only if 
		\[ A \subset \{a_1, 2a_1, \ldots, \ell a_1\} \]
		with \[ \frac{\ell(\ell+1)}{2} \le \frac{m(m+1)}{2} + k. \]
	\end{theorem}
	
	In this paper, following the approach of Carpenter et al., we prove similar results for the subsequence sum set $\Sigma(\mathbb{A})$ and the $s$-subset sum set $\Sigma^{(\ge s)}(A)$ (see Section \ref{sec:s-subsequecesum} for the definition), thereby improving upon the results of Mohan et al. The following are the main results of this paper.  
	\begin{theorem}\label{main-thereom-on-subsequencesum}
		Let $m \ge 4$ and $0 \le k \le m-4$ be non-negative integers. Let $\mathbb{A}=\{(a_1, r_1), (a_2, r_2), \ldots, (a_m,r_m)\}$ be a sequence of natural numbers such that $a_1<a_2<\cdots<a_m$. Then 
		\[ |\Sigma(\mathbb{A})| \le \sum_{i=1}^{m} ir_i + k + 1 \]
		if and only if 
		\[ \mathbb{A} \subset \{(a_1,r_1), (2a_1, r_2), \ldots, (\ell a_1, r_\ell)\} \]
		with \[ \frac{\ell(\ell+1)}{2} \le \sum_{i=1}^{m} ir_i + k. \]
	\end{theorem}
	
	\begin{theorem}\label{main-thereom-on-s-subsetsum}
		Let $m \ge 4$, $0 \le s \le m-2$, and $0 \le k \le m-s-4$ be integers. Let $A$ be a set of $m$ natural numbers. Then 
		\[ |\Sigma^{(\ge s)}(A)| \le \frac{m(m+1)}{2}-\frac{s(s+1)}{2}+k+1 \] 
		if and only if 
		\[ A \subset \{a_1, 2a_1, \ldots, \ell a_1\} \]
		with \[ \frac{\ell(\ell+1)}{2} \le \frac{m(m+1)}{2} + k. \]
	\end{theorem}

	\section{Stability of Subsequence sums}\label{sec:subsequecesum}
	
	\begin{lemma}\label{lemma:subsequencesum}
		Let $\mathbb{A}=\{(a_1, r_1), (a_2, r_2), \ldots, (a_m,r_m)\}$ be a sequence of natural numbers such that $a_1<a_2<\cdots<a_m$. Let $\mathbb{A}_i=\{(a_1, r_1), (a_2, r_2), \ldots, (a_i,r_i)\}$ for $i=1,2,\ldots, m$ and let $\mathbb{A}_0$ be the empty sequence. Then for every $i\ge 1$, we have 
		\[ |\Sigma(\mathbb{A}_i)\setminus\Sigma(\mathbb{A}_{i-1})| \ge ir_i. \]
		Moreover, if $i \ge 3$, the equality holds if and only if $\mathbb{A}_i=\{(a_1, r_1), (2a_1, r_2), \ldots, (ia_1,r_i)\}$. 
	\end{lemma}
	
	\begin{proof}
		For each $\ell=1,2,\ldots, r_i$, consider the following sequence of integers: 
		\begin{align}\label{eqn:list1}
			&r_1a_1+r_2a_2+\cdots+r_{i-2}a_{i-2}+r_{i-1}a_{i-1}+(\ell-1) a_i \nonumber \\             
			&<r_1a_1+r_2a_2+\cdots+r_{i-2}a_{i-2}+(r_{i-1}-1)a_{i-1}+\ell a_i \nonumber \\  
			&<r_1a_1+r_2a_2+\cdots+(r_{i-2}-1)a_{i-2}+r_{i-1}a_{i-1}+\ell a_i \nonumber \\  
			&\quad \vdots \\  
			&<r_1a_1+r_2a_2+(r_3-1)a_3+\cdots+r_{i-1}a_{i-1}+\ell a_i \nonumber \\  
			&<r_1a_1+(r_2-1)a_2+\cdots+r_{i-1}a_{i-1}+\ell a_i \nonumber \\  
			&<(r_1-1)a_1+r_2a_2+\cdots+r_{i-1}a_{i-1}+\ell a_i \nonumber \\  
			&<r_1a_1+r_2a_2+\cdots+r_{i-1}a_{i-1}+\ell a_i. \nonumber
		\end{align} 
		All except the smallest integer $r_1a_1+r_2a_2+\cdots+r_{i-2}a_{i-2}+r_{i-1}a_{i-1}$ in the above list belong to $\Sigma(\mathbb{A}_i)\setminus\Sigma(\mathbb{A}_{i-1})$. We thus have
		\begin{equation}\label{eqn-set-difference}
			|\Sigma(\mathbb{A}_i)\setminus\Sigma(\mathbb{A}_{i-1})| \ge ir_i.
		\end{equation} 
		This establishes the lower bound in the theorem.

		If the equality holds in equation (\ref{eqn-set-difference}), then the set $\Sigma(\mathbb{A}_i)\setminus\Sigma(\mathbb{A}_{i-1})$ contains precisely the sequence of elements mentioned in (\ref{eqn:list1}) except $r_1a_1+r_2a_2+\cdots+r_{i-2}a_{i-2}+r_{i-1}a_{i-1}$, and no other element. The following sequence of integers also belongs to the set $\Sigma(\mathbb{A}_i)$ for each $\ell=1,2,\ldots, r_i$:  
		\begin{align}\label{eqn:list2}
			&(r_1-1)a_1+r_2a_2+\cdots+r_{i-2}a_{i-2}+(r_{i-1}-1)a_{i-1}+\ell a_i \nonumber \\
			&<(r_1-1)a_1+r_2a_2+\cdots+(r_{i-2}-1)a_{i-2}+r_{i-1}a_{i-1}+\ell a_i \nonumber \\
			&\quad \vdots \\
			&<(r_1-1)a_1+(r_2-1)a_2+\cdots+r_{i-1}a_{i-1}+\ell a_i \nonumber \\
			&<r_1a_1+(r_2-1)a_2+\cdots+r_{i-1}a_{i-1}+\ell a_i \nonumber \\
			&<(r_1-1)a_1+r_2a_2+\cdots+r_{i-1}a_{i-1}+\ell a_i \nonumber \\
			&<r_1a_1+r_2a_2+\cdots+r_{i-1}a_{i-1}+\ell a_i. \nonumber 
		\end{align}
		On comparing the elements in (\ref{eqn:list1}) and (\ref{eqn:list2}), we obtain for each $j=2,\ldots,i-1$ that
		\begin{align*}
			&(r_1-1)a_1+r_2a_2+\cdots+r_{j-1}a_{j-1}+(r_{j}-1)a_j+r_{j+1}a_{j+1}+\cdots+r_{i-1}a_{i-1}+\ell a_i \\ 
			&\qquad = r_1a_1+r_2a_2+\cdots+r_{j}a_j+(r_{j+1}-1)a_{j+1}+r_{j+2}a_{j+2}+\cdots+r_{i-1}a_{i-1}+\ell a_i.
		\end{align*}
		This implies
		\[ a_{j+1}-a_{j}=a_1 \]
		for each $j=2,\ldots,i-1$. So, 
		\begin{equation}\label{eqn:ap}
			a_i-a_{i-1} = a_{i-1}-a_{i-2} = \cdots = a_3-a_2 = a_1. 
		\end{equation}
		To show that $\mathbb{A}_i=\{(a_1, r_1), (2a_1, r_2), \ldots, (ia_1,r_i)\}$ it only remain to show that \[a_2 - a_1 = a_1.\] 
		
		Consider the following two sequences of integers:
		\begin{align*}
			&(r_1-1)a_1+(r_2-1)a_2+r_3a_{3}+\cdots+r_{i-2}a_{i-2}+(r_{i-1}-1)a_{i-1}+\ell a_i \\
			&=r_1a_1+(r_2-1)a_2+r_3a_{3}+\cdots+r_{i-2}a_{i-2}+r_{i-1}a_{i-1}+(\ell-1) a_i \\
			&<(r_1-1)a_1+r_2a_2+r_3a_{3}+\cdots+r_{i-2}a_{i-2}+r_{i-1}a_{i-1}+(\ell-1) a_i \\
			&<(r_1-1)a_1+r_2a_2+r_3a_{3}+\cdots+r_{i-2}a_{i-2}+(r_{i-1}-1)a_{i-1}+\ell a_i \\
			&=(r_1-1)a_1+(r_2-1)a_2+r_3a_{3}+\cdots+r_{i-2}a_{i-2}+r_{i-1}a_{i-1}+\ell a_i.
		\end{align*}
		and
		\begin{align*}
			&r_1a_1+(r_2-1)a_2+r_3a_{3}+\cdots+r_{i-2}a_{i-2}+r_{i-1}a_{i-1}+(\ell-1) a_i \\
			&<r_1a_1+(r_2-1)a_2+r_3a_{3}+\cdots+r_{i-2}a_{i-2}+(r_{i-1}-1)a_{i-1}+\ell a_i \\
			&<(r_1-1)a_1+r_2a_2+r_3a_{3}+\cdots+r_{i-2}a_{i-2}+(r_{i-1}-1)a_{i-1}+\ell a_i.
		\end{align*}
		Observe that the first element in the above two lists of integers is the same and is an element of $\Sigma(\mathbb{A}_i)$. The same is also true for the third element. In between them, there is an element of $\Sigma(\mathbb{A}_i)$ and an element of $\Sigma(\mathbb{A}_{i-1})$. If they are not equal, then we get one more element of $\Sigma(\mathbb{A}_i)\setminus\Sigma(\mathbb{A}_{i-1})$. Therefore, they must be equal:
		\begin{align*}
			&(r_1-1)a_1+r_2a_2+r_3a_{3}+\cdots+r_{i-2}a_{i-2}+r_{i-1}a_{i-1}+(\ell-1) a_i \\ 
			&\qquad = r_1a_1+(r_2-1)a_2+r_3a_{3}+\cdots+r_{i-2}a_{i-2}+(r_{i-1}-1)a_{i-1}+\ell a_i. 
		\end{align*}  
		This implies 
		\[ a_2-a_1 = a_i-a_{i-1} \]
		for $i \geq 3$. Thus, by equation (\ref{eqn:ap}), we get
		\[ a_2-a_1 = a_1. \]
		This proves that $|\Sigma(\mathbb{A}_i)\setminus\Sigma(\mathbb{A}_{i-1})| = ir_i$ implies $\mathbb{A}_i=\{(a_1, r_1), (2a_1, r_2), \ldots, (ia_1,r_i)\}$.
		
		On the other hand, verifying that $|\Sigma(\mathbb{A}_i)\setminus\Sigma(\mathbb{A}_{i-1})| = ir_i$ for the sequence \[ \mathbb{A}_i=\{(a_1, r_1), (2a_1, r_2), \ldots, (ia_1,r_i)\}\] is straight forward.  
	\end{proof}
	
	As an easy application of this lemma, we give a new proof of Theorem \ref{thm:mistri-pandey-prakash}.
	
	\begin{proof}[Proof of Theorem \ref{thm:mistri-pandey-prakash}]
		Note that $\displaystyle{\Sigma(\mathbb{A}) = \{0\} \bigcup_{i=1}^{m} (\Sigma(\mathbb{A}_i)\setminus\Sigma(\mathbb{A}_{i-1})})$. We therefore have
		\begin{align*}
			|\Sigma(\mathbb{A})| 
			&= 1+\sum_{i=1}^{m} |\Sigma(\mathbb{A}_i)\setminus\Sigma(\mathbb{A}_{i-1})| \\ 
			&\ge 1+\sum_{i=1}^{m} ir_i. 
		\end{align*}
		Moreover, if $|\Sigma(\mathbb{A})| = 1+\sum_{i=1}^{m}ir_i$, then $|\Sigma(\mathbb{A}_i)\setminus\Sigma(\mathbb{A}_{i-1})| = ir_i$ for each $i=1,2,\ldots,m$. Now, Lemma 2.1 implies $\mathbb{A}_i=\{(a_1, r_1), (2a_1, r_2), \ldots, (ia_1,r_i)\}$ for each $i=1,2,\ldots,m$; hence 
		\[ \mathbb{A}=\{(a_1, r_1), (2a_1, r_2), \ldots, (ma_1,r_m)\}. \]
		
		The other direction, that is, $|\Sigma(\mathbb{A})| = 1+\sum_{i=1}^{m} ir_i$ if $\mathbb{A}_i=\{(a_1, r_1), (2a_1, r_2), \ldots, (ma_1,r_m)\}$, is easy to verify. 
	\end{proof}
	
	\begin{proof}[Proof of Theorem \ref{main-thereom-on-subsequencesum}]
		Assume that 
		\[ |\Sigma(\mathbb{A})| \le \sum_{i=1}^{m}ir_i + k + 1. \]
		As before, define the sequences 
		\[ \mathbb{A}_0=\emptyset \]
		and 
		\[ \mathbb{A}_i=\{(a_1, r_1), (a_2, r_2), \ldots, (a_i,r_i)\} \]
		for each $i=1,2,\ldots,m$. 
		
		Also, define \[ y_i= |\Sigma(\mathbb{A}_i)\setminus\Sigma(\mathbb{A}_{i-1})|-ir_i. \]
		From Lemma \ref{lemma:subsequencesum}, it follows that each $y_i$ is a non-negative integer. We thus have from Theorem \ref{thm:mistri-pandey-prakash} that 
		\[ 1+\sum_{i=1}^{m} |\Sigma(\mathbb{A}_i)\setminus\Sigma(\mathbb{A}_{i-1})| = |\Sigma(\mathbb{A})| \le \sum_{i=1}^{m} ir_i + k + 1. \]
		This implies 
		\[ \sum_{i=1}^{m} (y_i+ir_i) \le \sum_{i=1}^{m} ir_i + k \]
		\[ \Leftrightarrow \sum_{i=1}^{m} y_i \le k. \]
		So, there can be at most $k$ positive $y_i$ values. This then implies $y_{i_0}=0$ for some index $i_0 \ge m-k$. As $i_0-1 \ge m-k-1 \ge 3$ and $|\Sigma(\mathbb{A}_{i_0})\setminus\Sigma(\mathbb{A}_{i_0-1})| = i_{0}r_{i_0} $; we thus have from Lemma \ref{lemma-subsetsum} that 
		\[ \mathbb{A}_{i_0} = \{(a_1, r_1), (2a_1, r_2), \ldots, (i_0a_1,r_{i_0})\}. \] This implies 
		\[ \Sigma(\mathbb{A}_{i_0}) = \left\{(0,r_0), (a_1, r_1), (2a_1, r_2), \ldots, \left(\frac{i_0(i_0+1)}{2}a_1,r_{i_0}\right) \right\}, \]
		where $r_0$ is any natural number. That is, $\Sigma(\mathbb{A}_{i_0})$ is a homogeneous arithmetic progression  with initial term $0$.  
		
		Let $i_1$ be the largest index such that $\Sigma(\mathbb{A}_{i_1})$ is a homogeneous arithmetic progression with initial term $0$. We claim that $i_{1} = m$. 
		
		Suppose on the contrary that $i_1<m$. Observe that 
		\[ \Sigma(\mathbb{A}_{i_1+1}) = \bigcup_{\ell=0}^{r_{i_1+1}} (\ell a_{i_1+1} + \Sigma(\mathbb{A}_{i_1})). \]
		As $\Sigma(\mathbb{A}_{i_1+1})$ is not a homogeneous arithmetic progression with initial term $0$, but both the sets on the right-hand side of the above equality are, the union above is pairwise disjoint. We, therefore, have from Theorem \ref{thm:mistri-pandey-prakash} that
		\[ |\Sigma(\mathbb{A}_{i_1+1})\setminus\Sigma(\mathbb{A}_{i_1})| = r_{i_1+1} |\Sigma(\mathbb{A}_{i_1})|. \]
		So, 
		\begin{align*}
			y_{i_1+1} 
			&= |\Sigma(\mathbb{A}_{i_1+1})\setminus\Sigma(\mathbb{A}_{i_1})| - (i_1+1)r_{i_1+1} \\
			&\ge r_{i_1+1} |\Sigma(\mathbb{A}_{i_1})| - (i_1+1)r_{i_1+1} \\
			&\ge r_{i_1+1} \left[ \sum_{j=1}^{i_1} jr_j - i_1 \right].
		\end{align*}
		As $i_1$ is the largest index such that $\Sigma(\mathbb{A}_{i_1})$ is a homogeneous arithmetic progression with initial term $0$ it follows from Lemma \ref{lemma:subsequencesum} that $y_i \ge 1$ for all $i=i_1+1, i_1+2, \ldots, m$. Thus
		\begin{align*}
			\sum_{i=1}^{m} y_i
			&\ge \sum_{i=i_1+1}^{m} y_i \\
			&\ge y_{i_1+1} + (m-i_1-1) \\ 
			&\ge r_{i_1+1} \left[ \sum_{j=1}^{i_1} jr_j - i_1 \right] + (m-i_1-1) \\
			&\ge m-1 \\
			&> k,
		\end{align*}
		a contradiction. Therefore, $i_1=m$, and hence $\Sigma(\mathbb{A})$ ($= \Sigma(\mathbb{A}_m)$) is a homogeneous arithmetic progression  with initial term $0$. This implies 
		\[ \mathbb{A} \subset \{(a_1, r_1), (a_2, r_2), \ldots, (a_\ell,r_\ell)\}. \]
		That further implies
		\[ \Sigma(\mathbb{A}) \subset \left\{(0,r_0), (a_1, r_1), (2a_1, r_2), \ldots, \left(\frac{\ell(\ell+1)}{2}a_1,r_{\ell}\right) \right\}. \]
		Moreover,  
		\[ \frac{\ell(\ell+1)}{2} \le |\Sigma(\mathbb{A})|-1 \le \sum_{i=1}^{m} ir_i + k. \]
		This completes the proof of the theorem. 
	\end{proof}

	\section{Stability of \texorpdfstring{$s$}{s}-subsequence sums}\label{sec:s-subsequecesum}
	
	Let $s$ be a non-negative integer. Define the $s$-subsequnce sum set $\Sigma^{(\geq s)}(\mathbb{A})$ by 
	\[ \Sigma^{(\geq s)}(\mathbb{A}) = \left\{ \sum_{b \in \mathbb{B}} b: \mathbb{B} \subseteq \mathbb{A},\, |\mathbb{B}| \ge s \right\}. \]
	That is, the set $\Sigma^{(\geq s)}(\mathbb{A})$ contains the subsequence sums of $\mathbb{A}$ which are sums of at least $s$ terms with repetitions allowed. When all $r_i$ are the same and one, we write $\Sigma^{(\geq s)}(A)$ for $\Sigma^{(\geq s)}(\mathbb{A})$ and call the $s$-subset sum set in stead of $s$-subsequence sum set.

	\subsection{\texorpdfstring{$s$}{s}-subset sums}
	
	Let $A=\{a_1, a_2, \ldots, a_m\}$ be a set of natural numbers. Set $A_i = \{a_1, a_2, \ldots, a_i\}$. 
	
	\begin{lemma}\label{lemma-subsetsum}
		For every $i\ge 1$ and $0 \le s \le i$, we have 
		\[ |\Sigma^{(\ge s)}(A_i)\setminus\Sigma^{(\ge s)}(A_{i-1})| \ge i. \]
		Moreover, if $i\ge 3$ and $0 \le s \le i-2$, the equality holds in above if and only if $A_i=\{a_1, 2a_1, \ldots, ia_1\}$. 
	\end{lemma}
	
	\begin{proof}
		Consider the following sequence of integers:
		\begin{align}\label{eqn:list1-sec3}
			&a_{1}+a_{2}+\cdots+a_{i-1} \nonumber \\
			&<a_{1}+a_{2}+\cdots+a_{i-2}+a_i \nonumber \\
			&<a_{1}+a_{2}+\cdots+a_{i-3}+a_{i-1}+a_i \nonumber \\
			&\qquad \vdots \\
			&<a_{1}+a_{3}+\cdots+a_{i-1}+a_i \nonumber \\
			&<a_{2}+a_{3}+\cdots+a_{i-1}+a_i \nonumber \\
			&<a_{1}+a_{2}+\cdots+a_{i-1}+a_i. \nonumber 
		\end{align}
		Each of these element above except $a_{1}+a_{2}+\cdots+a_{i-1}$ (the largest element of $\Sigma^{(\ge s)}(A_{i-1})$) is in $\Sigma^{(\ge s)}(A_i)\setminus\Sigma^{(\ge s)}(A_{i-1})$. We thus have
		\begin{equation}\label{eqn-set-difference-3}
			|\Sigma^{(\ge s)}(A_i)\setminus\Sigma^{(\ge s)}(A_{i-1})| \ge i.
		\end{equation} 
		This establishes the lower bound. 
		
		Now, if the equality holds in equation (\ref{eqn-set-difference-3}), then the set $\Sigma^{(\ge s)}(A_i)\setminus\Sigma^{(\ge s)}(A_{i-1})$ contains precisely the $i$ elements mentioned in (\ref{eqn:list1-sec3}), and no other element. 
		
		Now, consider another sequence of integers:
		\begin{align}\label{eqn:list2-sec3}
			&a_{2}+\cdots+a_{i-2}+a_i \nonumber \\
			&<a_{2}+\cdots+a_{i-3}+a_{i-1}+a_i \nonumber \\
			&\qquad \vdots \\
			&<a_2+a_{4}+\cdots+a_{i-1}+a_i \nonumber \\
			&<a_{3}+a_{4}+\cdots+a_{i-1}+a_i \nonumber \\
			&<a_1+a_{3}+\cdots+a_{i-1}+a_i \nonumber \\
			&<a_{2}+a_{3}+\cdots+a_{i-1}+a_i \nonumber \\
			&<a_{1}+a_{2}+\cdots+a_{i-1}+a_i. \nonumber 
		\end{align}
		On comparing the elements in the above two lists (\ref{eqn:list1-sec3}) and (\ref{eqn:list2-sec3}), we obtain for each $\ell=2,\ldots,i-1$ that
		\[ a_1+a_2+\cdots+a_{\ell}+a_{\ell+2}+\cdots+a_i = a_2+\cdots+a_{\ell-1}+a_{\ell+1}+\cdots+a_i. \]
		This implies
		\[ a_{\ell+1}-a_{\ell}=a_1 \]
		for each $\ell=2,\ldots,i-1$. That is  
		\[ a_i-a_{i-1} = a_{i-1}-a_{i-2} = \cdots = a_3-a_2 = a_1. \] 
		To show that $A_i=\{a_1, 2a_1, \ldots, ia_1\}$ it only remain to show that $ a_2 = 2a_1$. 
		
		For $i \ge 3$, consider the following two sequences of integers:
		\begin{align*}
			&a_{3}+\cdots+a_{i-2}+a_i \\
			&=a_1+a_{3}+\cdots+a_{i-2}+a_{i-1} \qquad (\because a_i-a_{i-1}=a_1)\\
			&<a_2+a_{3}+\cdots+a_{i-2}+a_{i-1}\\
			&<a_{2}+a_{3}+\cdots+a_{i-2}+a_i\\
			&=a_{1}+a_{2}+\cdots+a_{i-1}.
		\end{align*}
		and
		\begin{align*}
			&a_1+a_{3}+\cdots+a_{i-2}+a_{i-1} \\
			&<a_1+a_{3}+\cdots+a_{i-2}+a_{i}\qquad (\because a_i-a_{i-1}=a_1)\\
			&<a_{2}+a_{3}+\cdots+a_{i-2}+a_i\\
			&=a_{1}+a_{2}+\cdots+a_{i-1}.
		\end{align*}
		Observe that the first element in the above two lists is the same and is an element of $\Sigma(A_i)$. The same is also true for the third element $a_{2}+a_{3}+\cdots+a_{i-2}+a_i$. In between them, there is an element of $\Sigma(A_i)$ and an element of $\Sigma(A_{i-1})$. If they are not equal, then we get one more element of $\Sigma(A_i)\setminus\Sigma(A_{i-1})$. Therefore, we must have 
		\[ a_2+a_{3}+\cdots+a_{i-2}+a_{i-1} = a_1+a_{3}+\cdots+a_{i-2}+a_{i}. \]
		Equivalently, \[ a_2-a_1 = a_i-a_{i-1} = a_1. \] 
		This proves that, if $|\Sigma^{(\ge s)}(A_i)\setminus\Sigma^{(\ge s)}(A_{i-1})| = i$, then $A=\{a_1, 2a_1, \ldots, ia_1\}$. 
		
		The other direction that $|\Sigma^{(\ge s)}(A_i)\setminus\Sigma^{(\ge s)}(A_{i-1})| = i$ for the sequence $A=\{a_1, 2a_1, \ldots, ia_1\}$ is easy to verify. This completes the proof of the lemma. 
	\end{proof}
	
	As an immediate application of this lemma, we obtain a new proof of the following theorem of Bhanja and Pandey \cite{BhanjaPandey2020}.

	\begin{theorem}\cite{BhanjaPandey2020}\label{thm:bhanja-pandey}
		Let $m \ge 1$ and $0 \le s \le m$ be two integers. Let $A$ be a set of $m$ natural numbers. Then 
		\[ |\Sigma^{(\ge s)}(A)| \ge \frac{m(m+1)}{2}-\frac{s(s+1)}{2}+1. \]
		Moreover, if $m\ge 3$ and $0 \le s \le m-2$, then the equality holds if and only if $A=\{a_1, 2a_1, \ldots, ma_1\}$ (a homogeneous arithmetic progression). 
	\end{theorem}
	
	\begin{proof} Note that $\Sigma^{(\ge s)}(A)$ can be written as the following pairwise disjoint union of sets: 
		\[ \Sigma^{(\ge s)}(A) = \{a_1+a_2+\cdots+a_{s}\} \bigcup_{i=s+1}^{m} (\Sigma^{(\ge s)}(A_i)\setminus\Sigma^{(\ge s)}(A_{i-1})).\] 
		We therefore have byLemmaa \ref{lemma-subsetsum} that
		\begin{align*}
			|\Sigma^{(\ge s)} (A)| 
			&= 1+\sum_{i=s+1}^{m} |\Sigma^{(\ge s)}(A_i)\setminus\Sigma^{(\ge s)}(A_{i-1})| \\
			&\ge 1+\sum_{i=s+1}^{m} i \\
			&= \frac{m(m+1)}{2}-\frac{s(s+1)}{2}+1. 
		\end{align*}
		Moreover, if $|\Sigma^{(\ge s)}(A)| = \frac{m(m+1)}{2}-\frac{s(s+1)}{2}+1$, then $|\Sigma^{(\ge s)}(A_i)\setminus\Sigma^{(\ge s)}(A_{i-1})| = i$ for each $i=s+1,s+2,\ldots,m$. Lemma 3.1 further implies $A_i=\{a_1, 2a_1, \ldots, ia_1\}$, for each $i=s+1,s+2,\ldots,m$. Hence, 
		\[ A=\{a_1, 2a_1, \ldots, ma_1\}. \]
		
		On the other hand, verification of the fact that $|\Sigma^{(\ge s)}(A)| = \frac{m(m+1)}{2}-\frac{s(s+1)}{2}+1$ for $A=\{a_1, 2a_1, \ldots, ma_1\}$ is straight forward.  
	\end{proof}
	
	\begin{proof}[Proof of Theorem \ref{main-thereom-on-s-subsetsum}]
		Assume that 
		\[ |\Sigma^{(\ge s)}(A)| \le \frac{m(m+1)}{2}-\frac{s(s+1)}{2}+k+1. \]
		Define $A_0=\emptyset$ and $A_i=\{a_1, a_2, \ldots, a_i\}$ for each $i=s+1,s+2,\ldots,m$. 
		
		Also, for each $i=s+1,s+2,\ldots,m$, define \[ y_i= |\Sigma^{(\ge s)}(A_i)\setminus\Sigma^{(\ge s)}(A_{i-1})| - i. \]
		By Lemma \ref{lemma-subsetsum}, each $y_i$ is a non-negative integer. We have from Theorem \ref{thm:bhanja-pandey} that 
		\[ 1+\sum_{i=s+1}^{m} |\Sigma^{(\ge s)}(A_i)\setminus\Sigma^{(\ge s)}(A_{i-1})| = |\Sigma^{(\ge s)}(A)| \le \frac{m(m+1)}{2}-\frac{s(s+1)}{2}+k+1 \]
		\[ \Leftrightarrow \sum_{i=s+1}^{m} (y_i+i) \le \frac{m(m+1)}{2}-\frac{s(s+1)}{2}+k \] 
		\[ \Leftrightarrow \sum_{i=s+1}^{m} y_i \le k. \]
		
		So, there can be at most $k$ positive $ y_i$ values among the $m-k-s$ values. This implies there is some index $i_0 \ge m-k-s$ such that $y_{i_0}=0$. As $i_0-1 \ge m-k-s-1 \ge 3$ and $|\Sigma^{(\ge s)}(A_{i_0})\setminus\Sigma^{(\ge s)}(A_{{i_0}-1})| = i_0 $, we have from Lemma \ref{lemma-subsetsum} that 
		\[ A_{i_0}=\{a_1, 2a_1, \ldots, i_0a_1\}. \]
		Hence
		\[ \Sigma^{(\ge s)}(A_{i_0}) = \left\{\frac{s(s+1)}{2}a_1, \left(\frac{s(s+1)}{2}+1\right)a_1, \ldots, \frac{i_0(i_0+1)}{2}a_1 \right\}. \]   
		
		Let $i_1$ be the largest index such that $\Sigma^{(\ge s)}(A_{i_1})$ is a homogeneous arithmetic progression with initial term $\frac{s(s+1)}{2}a_1$; that is 
		\[ \Sigma^{(\ge s)}(A_{i_1}) =  \left\{\frac{s(s+1)}{2}a_1, \left(\frac{s(s+1)}{2}+1\right)a_1, \ldots, \frac{i_1(i_1+1)}{2}a_1 \right\}.\] We claim that $i_{1} = m$. Suppose, on the contrary, that $i_1<m$. 
		
		Observe that 
		\[ \Sigma^{(\ge s)}(A_{i_1+1}) = \Sigma^{(\ge s)}(A_{i_1}) \cup (a_{i_1+1} + \Sigma^{(\ge s)}(A_{i_1})). \]
		As $\Sigma^{(\ge s)}(A_{i_1+1})$ is not a homogeneous arithmetic progression with initial term $\frac{s(s+1)}{2}a_1$, but both the sets on the right-hand side of the above equality are, the union above is pairwise disjoint. We, therefore, have 
		\[ |\Sigma^{(\ge s)}(A_{i_1+1})\setminus\Sigma^{(\ge s)}(A_{i_1})| = |\Sigma^{(\ge s)}(A_{i_1})|. \]
		Further, it follows from Theorem \ref{thm:bhanja-pandey} that 
		\begin{align*}
			y_{i_1+1} 
			&= |\Sigma^{(\ge s)}(A_{i_1+1})\setminus\Sigma^{(\ge s)}(A_{i_1})| - i_1 - 1 \\
			&= |\Sigma^{(\ge s)}(A_{i_1})| - i_1-1 \\
			&\ge \frac{i_1(i_1+1)}{2}-\frac{s(s+1)}{2} - i_1.
		\end{align*}
		As $i_1$ is the largest index such that $\Sigma^{(\ge s)}(A_{i_1})$ is a homogeneous arithmetic progression with initial term $\frac{s(s+1)}{2}a_1$, by Lemma \ref{lemma-subsetsum}, $y_i \ge 1$ for all $i=i_1+1, i_1+2, \ldots, m$. Thus,
		\begin{align*}
			\sum_{i=s+1}^{m} y_i
			&\ge \sum_{i=i_1+1}^{m} y_i \\
			&\ge y_{i_1+1} + (m-i_1-1) \\ 
			&\ge \frac{i_1(i_1+1)}{2}-\frac{s(s+1)}{2} - i_1 + (m-i_1-1) \\
			&\ge m-1 \\
			&> k,
		\end{align*}
		a contradiction. Therefore, $i_1=m$, and hence $\Sigma^{(\ge s)}(A)$ is a homogeneous arithmetic progression with initial term $\frac{s(s+1)}{2}a_1$.
		This implies 
		\[ A \subset \{a_1, 2a_1, \ldots, \ell a_1\}, \]
		for some $\ell$. That further implies 
		\[ \Sigma^{(\ge s)}(A) \subset   \left\{\frac{s(s+1)}{2}a_1, \left(\frac{s(s+1)}{2}+1\right)a_1, \ldots, \frac{\ell(\ell+1)}{2}a_1 \right\}. \]
		Moreover, 
		\[ \frac{\ell(\ell+1)}{2}-\frac{s(s+1)}{2}+1  \le |\Sigma^{(\ge s)}(A)|-1 \le \frac{m(m+1)}{2}-\frac{s(s+1)}{2} + k +1 \]
		\[ \Leftrightarrow \frac{\ell(\ell+1)}{2} \le \frac{m(m+1)}{2} + k. \]
		This completes the proof of the theorem. 
	\end{proof}

	\subsection{\texorpdfstring{$s$}{s}-subsequence sums}
	
	\begin{theorem}\label{main-thereom-on-s-subsequencesum}
		Let $m$ and $r$ be two natural numbers with $m \ge 4$. Let $\mathbb{A}$ be a sequence of $m$ distinct natural numbers, each appearing exactly $r$ times in $\mathbb{A}$. Let $s$ be a non-negative integer such that $s \le r(m-2)$. Let $n$ be the unique integer such that $(n-1)r \le s < nr$. If $k \le m-n-4$ is a non-negative integer, then 
		\[ |\Sigma^{(\ge s)}(\mathbb{A})| \le r\left(\frac{m(m+1)}{2}-\frac{n(n+1)}{2}\right)+n(nr-s)+k+1 \] 
		if and only if 
		\[ \mathbb{A} \subset \{(a,r_1), (2a, r_2), \ldots, (\ell a, r_\ell)\} \]
		for some natural number $a$ and \[ \frac{\ell(\ell+1)}{2} \le \frac{m(m+1)}{2} + k. \]
	\end{theorem}
	
	To prove this theorem, we recall a few basic definitions and foundational results from additive combinatorics. For any two natural number sets $A$ and $B$ the sumset $A+B$ is defined by \[ A+B = \{a+b: a \in A, b \in B\} \] and the $h$-fold sumset $hA$ is defined recursively by 
	\[ hA = (h-1)A+A. \]
	The following results are well-known in additive combinatorics.
	\begin{theorem}\cite{Nathanson1996}\label{theorem:sumset}
		Let $A$ and $B$ be nonempty finite sets of natural numbers. Then
		\[ \left| A+B \right| \geq |A|+|B|-1. \]
		Moreover, this lower bound is achieved if and only if $A$ and $B$ are arithmetic progressions with the same common difference.
	\end{theorem}
	
	\begin{theorem}\cite{Nathanson1996}\label{theorem:h-fold-sumset}
		Let $h\geq 1$ and $A$ be a nonempty finite set of natural numbers. Then
		\begin{center}
			$\left| hA\right| \geq h\left| A\right|  - h + 1$.
		\end{center}
		Moreover, this lower bound is achieved with $h \geq 2$ if and only if $A$ is an arithmetic progression. 
	\end{theorem}

	\begin{proof}[Proof of Theorem \ref{main-thereom-on-s-subsequencesum}] 
		Let $A=\{a_1, a_2, \ldots, a_m\}$ be the set of distinct terms of sequence $\mathbb{A}$, where $a_1 < a_2 < \cdots < a_m$. Set $p=s-(n-1)r$. Then, it is evident that 
		\begin{align}\label{eqn:s-subsequence-1}
			\Sigma^{(\ge s)}(\mathbb{A}) &\supset (r-p) \Sigma^{(\ge n-1)}(A) + p \Sigma^{(\ge n)}(A),
		\end{align}
		where $(r-p) \Sigma^{(\ge n-1)}(A)$ is the ($r-p$)-fold sumset of $\Sigma^{(\ge n-1)}(A)$ and $p \Sigma^{(\ge n)}(A)$ is the $p$-fold sumset of $\Sigma^{(\ge n)}(A)$.
		
		Applying Theorems \ref{theorem:sumset}, \ref{theorem:h-fold-sumset}, and \ref{thm:bhanja-pandey} on equation (\ref{eqn:s-subsequence-1}), we obtain that
		\begin{align}\label{eqn:s-subsequence-2}
			|\Sigma^{(\ge s)}(\mathbb{A})| 
			&\ge |(r-p) \Sigma^{(\ge n-1)}(A)| + |p \Sigma^{(\ge n)}(A)| - 1 \nonumber \\ 
			&\ge (r-p)|\Sigma^{(\ge n-1)}(A)|-(r-p)+1 + p|\Sigma^{(\ge n)}(A)|-p+1 - 1 \nonumber \\
			&= (r-p)|\Sigma^{(\ge n-1)}(A)| + p|\Sigma^{(\ge n)}(A)| - r + 1 \nonumber \\
			&= (r-p)|\Sigma^{(\ge n-1)}(A)| + (p-1)|\Sigma^{(\ge n)}(A)| + |\Sigma^{(\ge n)}(A)| - r + 1 \\
			&\ge (r-p) \left( \frac{m(m+1)}{2} - \frac{n(n-1)}{2} + 1 \right) + (p-1) \left( \frac{m(m+1)}{2} - \frac{n(n+1)}{2} + 1 \right) \nonumber \\ 
			&\quad+ |\Sigma^{(\ge n)}(A)| - r + 1 \nonumber \\
			&= (r-1)\left( \frac{m(m+1)}{2} - \frac{n(n+1)}{2} \right) + n(r-p) + |\Sigma^{(\ge n)}(A)| \nonumber \\
			&= (r-1)\left( \frac{m(m+1)}{2} - \frac{n(n+1)}{2} \right) + n(nr-s) + |\Sigma^{(\ge n)}(A)|. \nonumber
		\end{align}
		
		As \[ |\Sigma^{(\ge s)}(\mathbb{A})| \le r\left(\frac{m(m+1)}{2}-\frac{n(n+1)}{2}\right)+n(nr-s)+k+1,\]
		we obtain from equation (\ref{eqn:s-subsequence-2}) that 
		\[ |\Sigma^{(\ge n)}(A)| \le \frac{m(m+1)}{2} - \frac{n(n+1)}{2} + k + 1. \]
		Since $0 \le s \le r(m-2)$, we have $0 \le n \le m-2$. Therefore, Theorem \ref{main-thereom-on-s-subsetsum} implies that 
		\[ A \subset \{a_1, 2a_1, \dots, \ell a_1\} \]
		with
		\[
		\frac{\ell(\ell+1)}{2} \le \frac{m(m+1)}{2} + k.
		\]
		This implies 
		\[
		\mathbb{A} \subset \{(a_1, r_1), \dots, (\ell a_1, r_\ell)\}
		\]
		with
		\[
		\frac{\ell(\ell+1)}{2} \le \frac{m(m+1)}{2} + k.
		\]
		This completes the proof of the theorem. 
	\end{proof}

	\section*{Acknowledgements} This work is supported by the NBHM research grant 02011/50(4)/2025/R\&D-II/NBHM-RP/933. The author is thankful to the National Board for Higher Mathematics, India, for the financial support. 
	
	\section*{Disclosure} No artificial intelligence tools were used in the preparation or writing of this article. 
	
	\bibliographystyle{amsplain}

\end{document}